\documentclass[reqno]{amsart}
\usepackage[a4paper,left=2.35cm,right=2.35cm,top=2.45cm,bottom=2.45cm]{geometry}
\usepackage{amsmath,amssymb,amsthm,mathtools}
\usepackage{microtype}
\usepackage{enumitem}
\usepackage{lmodern}
\usepackage[T1]{fontenc}
\usepackage{tikz}
\usepackage{mathrsfs}
\usepackage{float}
\usepackage{needspace}
\usepackage{xcolor}

\usepackage[
    colorlinks=true,
    linkcolor=blue,
    citecolor=blue,
    urlcolor=black
]{hyperref}

\usepackage[noabbrev]{cleveref}

\allowdisplaybreaks
\newcommand{\C}{\mathbb{C}}

\newcommand{\rank}{\operatorname{rank}}

\newcommand{\norm}[1]{\left\lVert #1\right\rVert}
\newcommand{\abs}[1]{\left\lvert #1\right\rvert}
\newcommand{\ip}[2]{\left\langle #1,#2\right\rangle}

\theoremstyle{plain}
\newtheorem{lemma}{Lemma}[section]
\newtheorem{theorem}[lemma]{Theorem}
\newtheorem{example}[lemma]{Example}
\newtheorem{corollary}[lemma]{Corollary}

\theoremstyle{definition}
\newtheorem{definition}[lemma]{Definition}

\theoremstyle{remark}
\newtheorem{remark}[lemma]{Remark}

\begin{document}
\title{\bfseries Hypercyclicity of Backward Shifts on Infinite Lattice Graphs}

\author[C. Wang, A. Li]{Cui Wang$^{*}$, Anna Li}

\address{\newline Cui Wang, School of Mathematics and Statistics, Henan Normal
University, Xinxiang, 453007, China.}
\email{cuiwang2016@126.com}

\address{\newline Anna Li, School of Mathematics and Statistics, Henan Normal
University, Xinxiang, 453007, China.}
\email{lanna898998@163.com}



\date{}
\thanks{\noindent $^*$Corresponding author.}
\thanks{The work was supported in part by the Henan Provincial Postdoctoral Research Grant (Nos. H N2025013)}

\begin{abstract}
We investigate the hypercyclicity, weak mixing, and mixing of weighted backward shifts on weighted $\ell^p$ and $c_0$ spaces over the infinite lattice graphs. As for these dynamical properties, although the relevant theory on finite lattice graphs is relatively well developed, necessary and sufficient conditions for general weights on infinite lattice graphs are still lacking. To address these issues, we employ the diagonal decomposition of the lattice graphs and a finite-dimensional convex separation lemma to reduce the iterates of the backward shift to a problem involving finite-dimensional matrices. 
This establishes precise necessary and sufficient conditions for arbitrary admissible weight: hypercyclicity is equivalent to weak mixing, and both hold if and only if there exists a strictly increasing sequence such that, for each fixed diagonal index, the minimal dual norm of the corresponding matrices tends to infinity along this sequence; mixing is equivalent to the condition that this quantity tends to infinity along the entire sequence. As applications, we present a dynamical criterion based on the smallest singular values in the Hilbert space, and derive the existing criterion based on exponential growth weights as a special case. Finally, we also construct a bounded backward shift operator on the weighted \(c_0\) space, showing that weak mixing need not imply mixing, thereby confirming the sharpness of the criterion obtained.
\end{abstract}

\maketitle
\vspace{-1.5em}

\section{Introduction}

Linear dynamics studies the orbit structure of continuous linear operators on topological vector spaces, with its core concepts including hypercyclicity, weak mixing, and topological mixing. Let \(X\) be a separable Banach space and let \(T\in\mathcal L(X)\) be a bounded linear operator. An operator \(T\) is said to be \emph{hypercyclic} if the orbit
\[
\operatorname{Orb}(T,x)=\{T^n x:n\in\mathbb N_0\}
\]
of some vector \(x\in X\) is dense in \(X\).
In this case, \(x\) is referred to as a hypercyclic vector for \(T\), and the set of all such vectors is dense in \(X\). Weak mixing and mixing describe progressively stronger forms of dynamical transitivity. The study of operators with dense orbits has a long history. Early on, Rolewicz\cite{Rolewicz1969} provided a classic example in this direction. Subsequent developments include the work of Godefroy and Shapiro \cite{GodefroyShapiro1991}, as well as the general theory established by Grosse-Erdmann \cite{GrosseErdmann1999} and by Bayart and Matheron \cite{BayartMatheron2009}.

In linear dynamical systems, weighted shifts are an important class of operators. Their relatively simple algebraic structure often allows their dynamical properties to be characterized by the underlying weights. For such operators, Salas \cite{Salas1995} provided necessary and sufficient conditions, expressed in terms of weight sequences, for the hypercyclicity of unilateral and bilateral weighted backward shifts on Hilbert spaces. Costakis and Sambarino \cite{CostakisSambarino2004} characterized the mixing of weighted backward shifts. Moreover, Chan and Seceleanu \cite{ChanSeceleanu2012} proved that, on the corresponding $\ell^p$ spaces ($1\le p<\infty$), a unilateral or bilateral weighted backward shift is hypercyclic provided that one of its orbits has a nonzero limit point.

Extending the theory of weighted shifts from classical sequence spaces to spaces associated with directed graphs is one of the important directions in its development. In particular, weighted shifts on directed trees provide a natural framework. Jab{\l}o\'nski, Jung, and Stochel \cite{Jablonski2012} systematically established the operator-theoretic foundations of weighted shifts on directed trees. 
Then, Martínez-Avendaño \cite{MartinezAvendano2017} investigated the hypercyclicity of the forward and backward shifts on weighted $L^p$ spaces, and obtained necessary and sufficient conditions for the hypercyclicity of the backward shifts in certain cases.
Subsequently, Grosse-Erdmann and Papathanasiou
\cite{GrosseErdmannPapathanasiou2023} developed the boundedness of weighted shift operators defined on the space of directed tree sequences, and determined when they are hypercyclic, weakly mixing, and mixing. 

Although research on directed trees is relatively well developed, studying the backward shifts on lattice graphs is considerably more difficult than studying it on directed trees. Lattice graphs have a combinatorial structure that differs from that of directed trees: a vertex
may have more than one parent, and distinct directed paths may lead to the same vertex. As a result, iterates
of the associated backward shift involve contributions
from multiple paths, making their dynamical analysis
substantially more complicated.

Recently, Baranov, Lishanskii and Papathanasiou
\cite{Baranov2026} studied backward shifts on lattice
graphs and obtained several results concerning their
dynamical properties. In particular, for the infinite
lattice graph $G_\infty=\mathbb N\times\mathbb N$,
they established the following theorem.

\begin{theorem}[{\cite[Theorem 2.3]{Baranov2026}}]
Let $B$ be the backward shift on $G_\infty$, and let
$X$ be any of the spaces
$\ell^p(V_\infty,\rho)$, $1\leq p<\infty$, or
$c_0(V_\infty,\rho)$. Assume that $B$ is bounded on $X$.
Then the following assertions hold:
\begin{enumerate}[label=(\roman*)]
\item If
\[
\limsup_{i+j\to\infty}
\abs{\rho_{v_{i,j}}}^{1/(i+j)}<2,
\]
then $B$ is mixing on $X$.

\item If there exists a constant $c>0$ such that
\[
\abs{\rho_{v_{i,j}}}\geq c\,2^{i+j},
\qquad i,j\geq0,
\]
then $B$ is not hypercyclic on $X$.
\end{enumerate}
\end{theorem}

Although the above results provide sufficient conditions for mixing and obstructions to hypercyclicity, they do not yield a necessary and sufficient characterization for arbitrary admissible weights. Subsequently, Chen, Wang, and Zhou \cite{ChenWangZhou2026} investigated $\mathcal F$-transitivity, including the case of radial weights on the infinite lattice graphs. Chen, Dong, and Zhou \cite{ChenDongZhou2026} further studied frequent hypercyclicity and chaos on lattice graphs of finite width. At present, there are no general guidelines available for characterizing these dynamical properties of arbitrary admissible weights on infinite lattice graphs.

In this paper, we establish necessary and sufficient
conditions for hypercyclicity, weak mixing and mixing
of backward shifts on weighted $\ell^p$ and $c_0$
spaces over the infinite lattice graphs.
The key idea is to decompose the lattice into diagonals and represent the iterates of the corresponding backward shift by finite-dimensional matrices $C_{d,n}$. We then introduce
\[
\gamma_d(n)
=
\min_{\|a\|_2=1}
\|C_{d,n}^*a\|_{\ell^q},
\]
This metric can measure the uniform behavior of the adjoint matrix across all output directions. In this more general framework, we establish precise criteria for the dynamical properties under consideration.

The paper is organized as follows. In Section 2, we present the basic notions of linear dynamics and introduce the infinite quadrant lattice graph \(G_\infty\), the associated weighted \(\ell^p\) and \(c_0\) spaces, and the backward shifts. In Section 3, we represent the restrictions of the iterates of the backward shifts between diagonal subspaces by finite-dimensional matrices \(C_{d,n}\), and introduce the associated quantity \(\gamma_d(n)\). We also establish a finite-dimensional preimage estimate based on a convex separation argument, which yields an exact preimage theorem for the corresponding matrix. In Section 4, we establish necessary and sufficient conditions for hypercyclicity, weak mixing and mixing under arbitrary admissible weights. We further specialize our criteria to the Hilbert space setting, recover the previously known results, and construct an example showing that hypercyclicity and weak mixing do not necessarily imply mixing.

\section{Notations and preliminaries}

Let $X$ be a separable Banach space and let
$T\in\mathcal L(X)$ be a bounded linear operator.
We first recall some basic notions from linear dynamics
that will be used throughout the paper.

\begin{definition}
The operator \(T\) is called:
\begin{enumerate}
    \item[(i)] The operator \(T\) is called \emph{topologically transitive} if, for every pair of nonempty open subsets \(U,V\subset X\), there exists \(n\ge0\) such that \(T^n(U)\cap V\neq\varnothing\);
    \item[(ii)] The operator \(T\) is called \emph{weakly mixing} if \(T\oplus T\) is hypercyclic on \(X\oplus X\), where
    \[
    (T\oplus T)(x,y)=(Tx,Ty);
    \]
    \item[(iii)] The operator \(T\) is called \emph{mixing} if, for every pair of nonempty open subsets \(U,V\subset X\), there exists \(N\ge0\) such that \(T^n(U)\cap V\neq\varnothing\) for every \(n\ge N\).
\end{enumerate}
\end{definition}

By the Birkhoff transitivity theorem, hypercyclicity
and topological transitivity are equivalent for
continuous linear operators on separable Banach spaces.
Consequently, weak mixing is equivalent to the
topological transitivity of \(T\oplus T\).

These notions satisfy the following implications:
\[
\text{mixing}
\Longrightarrow
\text{weakly mixing}
\Longrightarrow
\text{hypercyclic}.
\]
For further background on these notions, we refer to
\cite{BayartMatheron2009,
GrosseErdmannPapathanasiou2023}.

We now introduce directed trees. Weighted
shift operators provide a natural class of examples
in linear dynamics. Besides the classical unilateral
and bilateral shifts, a particularly fruitful
generalization is obtained by replacing the index
set $\mathbb N_0$ or $\mathbb Z$ with a directed graph.

We recall that a directed graph is a pair
$\mathscr T=(V,E)$, where $V$ is a countable set
of vertices and
\[
E\subseteq V\times V
\]
is a set of directed edges. We write $u\to v$
if $(u,v)\in E$.

If $u\to v$, then $u$ is called a \emph{parent}
of $v$. If $v$ has a unique parent, we denote it
by $\operatorname{par}(v)$. A vertex without
a parent is called a \emph{root}. For $u\in V$,
the set of its children is denoted by
\[
\operatorname{Chi}(u)
=
\{v\in V:u\to v\}.
\]

\begin{definition}
A directed graph $\mathscr T=(V,E)$ is called
a \emph{directed tree} if it is connected, has no
directed cycles, and every vertex has at most
one parent.
\end{definition}

Unlike directed trees, lattice graphs may have
vertices with more than one parent. In particular, distinct directed paths may have the
same initial vertex and terminal vertex. Several classes of such graphs were
considered by Baranov, Lishanskii and Papathanasiou
\cite{Baranov2026}, including finite-width and
infinite lattice graphs.

More precisely, for each $m\in\mathbb N$, let
$G_m=(V_m,E_m)$ be the directed graph with
\[
V_m
=
\{v_{i,j}:0\leq i\leq m-1,\ j\in\mathbb N_0\},
\]
and
\[
\begin{aligned}
E_m
={}&
\{(v_{i,j},v_{i,j+1}):
0\leq i\leq m-1,\ j\in\mathbb N_0\}\\
&\cup
\{(v_{i,j},v_{i+1,j}):
0\leq i\leq m-2,\ j\in\mathbb N_0\}.
\end{aligned}
\]
Thus, $G_m$ is a lattice graph of finite width
$m$ and infinite length. Its two-sided counterpart
\(\widetilde G_m=(\widetilde V_m,\widetilde E_m)\)
is obtained by replacing \(\mathbb N_0\) in the
second coordinate with \(\mathbb Z\). In particular,
\[
\widetilde V_m
=
\{v_{i,j}:0\leq i\leq m-1,\ j\in\mathbb Z\}.
\]

Allowing the width to be infinite gives the lattice graphs $G_\infty$ and
$\widetilde G_\infty$, whose vertex sets are,
respectively,
\[
V_\infty=\mathbb N_0\times\mathbb N_0,
\qquad
\widetilde V_\infty=\mathbb Z\times\mathbb N_0.
\]
In all these graphs, the edges are oriented in
the positive coordinate directions.

In this paper, we focus on the lattice graph
$G_\infty=(V_\infty,E_\infty)$, where
\[
V_\infty=\{v_{i,j}:i,j\in\mathbb N_0\},
\qquad
E_\infty=\{(v_{i,j},v_{i+1,j}),(v_{i,j},v_{i,j+1}):i,j\in\mathbb N_0\}.
\]

Each vertex $v_{i,j}$ has precisely two children,
namely $v_{i+1,j}$ and $v_{i,j+1}$. On the other
hand, whenever $i,j\geq1$, the vertex $v_{i,j}$
has two parents:
\[
\operatorname{Par}(v_{i,j})
=
\{v_{i-1,j},v_{i,j-1}\}.
\]
Consequently, $G_\infty$ is not a directed tree.
In particular, distinct directed paths may lead
to the same vertex, a feature that distinguishes
the lattice graph from directed trees.

% Ensure sufficient space for the text and figure
\Needspace{8cm}

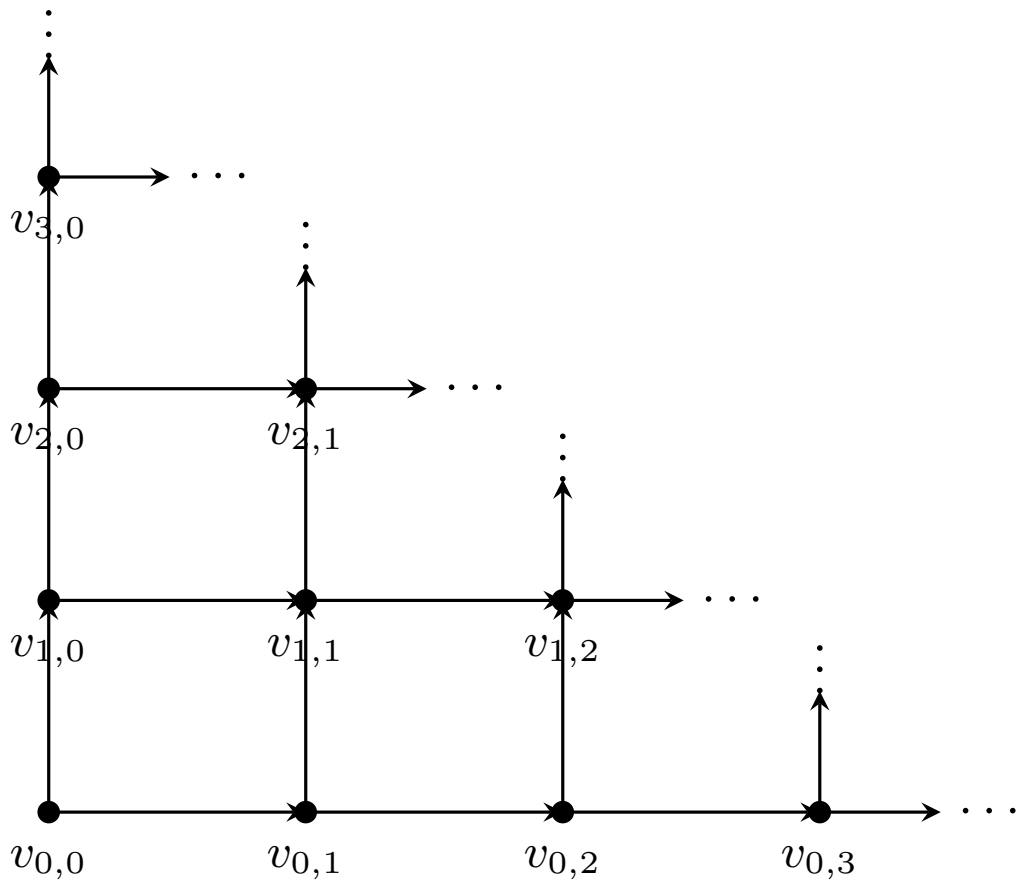
\begin{figure}[H]
\centering
\begin{tikzpicture}[
    vertex/.style={circle,fill=black,inner sep=1.5pt},
    edge/.style={->,>=stealth,semithick}
]

% Vertices: triangular arrangement
\coordinate (v00) at (0,0);
\coordinate (v01) at (1.7,0);
\coordinate (v02) at (3.4,0);
\coordinate (v03) at (5.1,0);

\coordinate (v10) at (0,1.4);
\coordinate (v11) at (1.7,1.4);
\coordinate (v12) at (3.4,1.4);

\coordinate (v20) at (0,2.8);
\coordinate (v21) at (1.7,2.8);

\coordinate (v30) at (0,4.2);

% Horizontal arrows
\draw[edge] (v00)--(v01);
\draw[edge] (v01)--(v02);
\draw[edge] (v02)--(v03);

\draw[edge] (v10)--(v11);
\draw[edge] (v11)--(v12);

\draw[edge] (v20)--(v21);

% Vertical arrows
\draw[edge] (v00)--(v10);
\draw[edge] (v01)--(v11);
\draw[edge] (v02)--(v12);

\draw[edge] (v10)--(v20);
\draw[edge] (v11)--(v21);

\draw[edge] (v20)--(v30);

% Infinite extension to the right
\draw[edge] (v03)--++(0.8,0);
\node at (6.25,0) {$\cdots$};

\draw[edge] (v12)--++(0.8,0);
\node at (4.55,1.4) {$\cdots$};

\draw[edge] (v21)--++(0.8,0);
\node at (2.85,2.8) {$\cdots$};

\draw[edge] (v30)--++(0.8,0);
\node at (1.15,4.2) {$\cdots$};

% Infinite extension upward
\draw[edge] (v03)--++(0,0.8);
\node at (5.1,1.05) {$\vdots$};

\draw[edge] (v12)--++(0,0.8);
\node at (3.4,2.45) {$\vdots$};

\draw[edge] (v21)--++(0,0.8);
\node at (1.7,3.85) {$\vdots$};

\draw[edge] (v30)--++(0,0.8);
\node at (0,5.25) {$\vdots$};

% Vertices and labels
\foreach \name/\lab in {
 v00/{0,0},v01/{0,1},v02/{0,2},v03/{0,3},
 v10/{1,0},v11/{1,1},v12/{1,2},
 v20/{2,0},v21/{2,1},v30/{3,0}
}{
    \node[vertex] at (\name) {};
    \node[below=3pt,font=\small] at (\name)
    {$v_{\lab}$};
}

\end{tikzpicture}
\caption{A schematic representation of the graph $G_\infty$.}
\label{fig:lattice}
\end{figure}

A finite portion of the graph $G_\infty$ is illustrated
in Figure~\ref{fig:lattice}.

For each $d\in\mathbb N_0$, we denote by
\[
D_d
=
\{v_{s,d-s}:0\leq s\leq d\}
\]
the $d$-th diagonal of $G_\infty$.

Throughout, $\mathbb{C}^m$ denotes the $m$-dimensional
complex vector space equipped with the standard inner
product
\[
\langle u,v\rangle
=\sum_{j=1}^{m}u_j\overline{v_j}
\]
and the associated Euclidean norm $\|\cdot\|_2$.
In this paper, \(\|\cdot\|\) denotes the operator norm on the relevant Banach space; when applied to finite-dimensional matrices, unless otherwise specified, it denotes the matrix norm induced by the Euclidean norm.

For any function $f:V_\infty\to\mathbb C$, the set
$\{v\in V_\infty:f(v)\neq0\}$ is called the support of
$f$ and is denoted by $\operatorname{supp}(f)$.
Let $\rho=(\rho_{v_{i,j}})_{i,j\geq0}$ be a family
of nonzero complex numbers. We write
$|\rho_{v_{i,j}}|$ for the modulus of the weight
at the vertex $v_{i,j}$.

For $1\leq p<\infty$, we consider the weighted
sequence space
\[
\ell^p(V_\infty,\rho)
=
\left\{
f:V_\infty\to\mathbb C:
\sum_{i,j\geq0}
|\rho_{v_{i,j}}|^p
|f(v_{i,j})|^p<\infty
\right\},
\]
equipped with the norm
\[
\|f\|_{\ell^p(V_\infty,\rho)}
=
\left(
\sum_{i,j\geq0}
|\rho_{v_{i,j}}|^p
|f(v_{i,j})|^p
\right)^{1/p}.
\]

We also consider the weighted space
\[
c_0(V_\infty,\rho)
=
\left\{
f:V_\infty\to\mathbb C:
\big(
|\rho_{v_{i,j}}|f(v_{i,j})
\big)_{i,j\geq0}
\in c_0(V_\infty)
\right\},
\]
equipped with the norm
\[
\|f\|_{c_0(V_\infty,\rho)}
=
\sup_{i,j\geq0}
|\rho_{v_{i,j}}|\,|f(v_{i,j})|.
\]

By \cite[(2.2)]{Baranov2026}, the operator $B$ is
bounded on $\ell^p(V_\infty,\rho)$ and
$c_0(V_\infty,\rho)$ if and only if there exists
a constant $C>0$ such that
\begin{equation}
\abs{\rho_{v_{i,j}}}
\leq
C\min\{\abs{\rho_{v_{i+1,j}}},
\abs{\rho_{v_{i,j+1}}}\},
\qquad i,j\geq0.
\label{in1}
\end{equation}

We write $c_{00}(V_\infty)$ for the space of
finitely supported functions on $V_\infty$,
and simply write $c_{00}$ for short.
It is dense in each of the spaces above. 

The backward shift associated with $G_\infty$
is defined by
\begin{equation}
(Bf)(v_{i,j})
=
f(v_{i+1,j})+f(v_{i,j+1}).
\label{eq:backward-shift}
\end{equation}
Thus, $B$ is the unweighted backward shift on
the lattice graph, while the weights enter
through the norm of the underlying sequence
space.

It will be convenient to write
\[
B=L_1+L_2,
\]
where
\[
(L_1f)(v_{i,j})=f(v_{i+1,j}),
\qquad
(L_2f)(v_{i,j})=f(v_{i,j+1}).
\]
Clearly, these two coordinate shifts commute:
\[
L_1L_2=L_2L_1.
\]

Throughout the paper, we assume that $B$ is
bounded on the space $X$ under consideration,
where
\[
X=\ell^p(V_\infty,\rho),\quad 1\leq p<\infty,
\qquad\text{or}\qquad
X=c_0(V_\infty,\rho).
\]

For $m\geq0$, let $P_m$ denote the projection
onto the $m$-th diagonal $D_m$. More precisely,
for $f\in X$, define
\[
(P_mf)(v_{i,j})
=
\begin{cases}
f(v_{i,j}), & i+j=m,\\
0, & i+j\neq m.
\end{cases}
\]
Since the norms on $X$ are lattice norms,
each $P_m$ is contractive.

Moreover, we have
\begin{equation}
P_dB^n=B^nP_{n+d},
\qquad d,n\geq0.
\label{eq:diagonal-projection}
\end{equation}
Indeed, the component of $B^nf$ on $D_d$
depends only on the component of $f$ on
$D_{n+d}$.

\section{A finite-dimensional representation of the iterates}
Using the diagonal decomposition given in the previous section, we can reduce the study of the iterates of the operator \(B\) to analyzing its action on the diagonal subspaces. More precisely, for fixed \(d\ge 0\) and \(n\ge 1\), when \(B^n\) is restricted to functions whose support lies in \(D_{n+d}\), the resulting restricted operator maps into the subspace of functions supported on \(D_d\). We first choose suitable weighted coordinates to represent this restricted operator as a finite-dimensional matrix. We then establish a finite-dimensional preimage estimate and apply it to the matrice. The resulting exact preimage theorem will provide the basis for deriving the dynamical criteria in the next section.

We adopt the convention
\[
\binom{n}{t}=0,
\qquad t<0\ \text{or}\ t>n.
\]

Fix $d\geq0$ and $n\geq1$. Define the matrix
\[
C_{d,n}=\bigl(C_{d,n}(s,r)\bigr)_{\substack{0\leq s\leq d\\0\leq r\leq n+d}}
\]
by
\begin{equation}
C_{d,n}(s,r)
=
\frac{\abs{\rho_{v_{s,d-s}}}}{\abs{\rho_{v_{r,n+d-r}}}}
\binom{n}{r-s}.
\label{eq:matrix-entry}
\end{equation}
Thus, $C_{d,n}$ is a $(d+1)\times(n+d+1)$ matrix.

\begin{lemma}[]\label{lem:diagonal-iterate}
Let $f$ be supported on $D_{n+d}$. Define the weighted input and output vectors
\[
x=(x_r)_{r=0}^{n+d}
=
\left(
\left|\rho_{v_{r,n+d-r}}\right|f(v_{r,n+d-r})
\right)_{r=0}^{n+d}
\in\mathbb C^{n+d+1},
\]
\[
y=(y_s)_{s=0}^{d}
=
\left(
\left|\rho_{v_{s,d-s}}\right|(B^nf)(v_{s,d-s})
\right)_{s=0}^{d}
\in\mathbb C^{d+1}.
\]
Then, for every $0\leq s\leq d$, we have
\begin{equation}
(B^nf)(v_{s,d-s})
=
\sum_{r=0}^{n+d}\binom{n}{r-s}f(v_{r,n+d-r}),
\label{eq:iterate-coordinate}
\end{equation}
and the vectors satisfy
\begin{equation}
y=C_{d,n}x.
\label{eq:weighted-coordinate}
\end{equation}
\end{lemma}

\begin{proof}
Recall that $B=L_1+L_2$ and $L_1L_2=L_2L_1$. The binomial theorem therefore gives
\[
B^n=(L_1+L_2)^n
=\sum_{t=0}^n\binom nt L_1^tL_2^{n-t}.
\]

At the vertex $v_{s,d-s}$, we have
\[
(L_1^tL_2^{n-t}f)(v_{s,d-s})
=f(v_{s+t,d-s+n-t}).
\]
Putting $r=s+t$, so that $t=r-s$, yields~\eqref{eq:iterate-coordinate}. Here we use the convention $\binom{n}{k}=0$ for $k\notin\{0,\dots,n\}$, so the sum may be taken over $0\le r\le n+d$.

It remains to verify the matrix identity. For each $0\leq s\leq d$, the definition of $C_{d,n}$ and the coordinates $x_r$ give
\[
\begin{aligned}
(C_{d,n}x)_s
&=\sum_{r=0}^{n+d}
\frac{\abs{\rho_{v_{s,d-s}}}}{\abs{\rho_{v_{r,n+d-r}}}}
\binom{n}{r-s}
\abs{\rho_{v_{r,n+d-r}}}f(v_{r,n+d-r})\\
&=\abs{\rho_{v_{s,d-s}}}
\sum_{r=0}^{n+d}\binom{n}{r-s}f(v_{r,n+d-r})\\
&=\abs{\rho_{v_{s,d-s}}}(B^nf)(v_{s,d-s})\\
&=y_s.
\end{aligned}
\]

Because $x_s$ and $y_s$ denote the $s$-th components of $x$ and $y$, respectively, we then arrive at $y = C_{d,n}x$.

\end{proof}

For any
$x=(x_0,\ldots,x_{n+d})\in\mathbb C^{n+d+1}$, the corresponding function is uniquely determined by the following formula
\[
f(v_{r,n+d-r})
=
\frac{x_r}{|\rho_{v_{r,n+d-r}}|},
\qquad 0\leq r\leq n+d,
\]
here $|\rho_{v_{r,n+d-r}}| \neq 0$ and $f$ vanishes identically outside $D_{n+d}$. Thus, the map $f\mapsto x$ is a bijection from
$\{f\in X:\operatorname{supp}f\subseteq D_{n+d}\}$
onto $\mathbb C^{n+d+1}$.

Because \(f\) is supported on \(D_{n+d}\), we have
\[
\|f\|_X=\|x\|_{\ell^p}\quad(\text{or }\|x\|_{\ell^\infty}),
\qquad
\|B^nf\|_X=\|y\|_{\ell^p}\quad(\text{or }\|y\|_{\ell^\infty}).
\]
Therefore, restricting $B^n$ to functions supported on $D_{n+d}$ is isometrically equivalent to the matrix map $x\mapsto C_{d,n}x$.

We now point out that $C_{d,n}$ has full row rank. In fact, since \(\binom{n}{r-s}=0\) for \(r<s\), the square matrix formed by the columns indexed by $r=0,\dots,d$ is upper triangular. Its diagonal entries are
\[
C_{d,n}(s,s)
=
\frac{\abs{\rho_{v_{s,d-s}}}}{\abs{\rho_{v_{s,n+d-s}}}}\neq0.
\]

Consequently,
\[
\rank C_{d,n}=d+1.
\]

In this paper, q is taken as the conjugate exponent of p, that is, \(1/p+1/q=1\) (with the convention \(q=\infty\) when \(p=1\)). Now, we introduce a quantity:
\begin{equation}
\gamma_d(n)
=
\min_{\norm{a}_2=1}\norm{C_{d,n}^*a}_{\ell^q},
\label{eq:gamma-definition}
\end{equation}
here $C_{d,n}^*$ denotes the conjugate transpose
of $C_{d,n}$.
We can expand it as follows:
\begin{equation}
\gamma_d(n)
=
\min_{\sum_{s=0}^d|a_s|^2=1}
\left\|
\left(
\frac{
\displaystyle\sum_{s=0}^d
\abs{\rho_{v_{s,d-s}}}\binom{n}{r-s}a_s
}{\abs{\rho_{v_{r,n+d-r}}}}
\right)_{r=0}^{n+d}
\right\|_{\ell^q}.
\label{eq:gamma-expanded}
\end{equation}

Because $C_{d,n}$ has full row rank, its adjoint $C_{d,n}^*$ is injective. Since the Euclidean unit sphere in $\C^{d+1}$ is compact, it follows that
$
\gamma_d(n)>0
$
for every fixed $d\geq0$ and $n\geq1$.

The minimization in \eqref{eq:gamma-definition} is taken over all unit vectors in the output space. This accounts for possible cancellation among linear combinations of the rows of \(C_{d,n}\), which cannot be detected by considering the rows individually. 

\begin{lemma}\label{lem:finite-dimensional-preimage}
Let $1\leq p\leq\infty$. We denote by $\ell_N^p$
the finite-dimensional sequence space $\mathbb C^N$
equipped with the norm
\[
\|x\|_p=
\begin{cases}
\displaystyle
\left(\sum_{j=1}^N|x_j|^p\right)^{1/p},
&1\leq p<\infty,\\[8pt]
\displaystyle
\max_{1\leq j\leq N}|x_j|,
&p=\infty.
\end{cases}
\]
Let $A:\ell_N^p\to\mathbb C^m$ be a surjective
linear operator.
Define
\[
\delta(A)
=
\min_{\|a\|_2=1}\|A^*a\|_q.
\]
Here, $A^*$ denotes the conjugate transpose of $A$.
Then $\delta(A)>0$, and for every $y\in\mathbb C^m$,
there exists $x\in\ell_N^p$ such that
\[
Ax=y,\qquad
\|x\|_p\leq\frac{\|y\|_2}{\delta(A)}.
\]
\end{lemma}
\begin{proof}
We divide the proof into several steps. And we first present the proof for
$\ell^p(V,\rho)$, where $1<p<\infty$. The other two cases can be
handled similarly.

\medskip
\noindent
\textit{Step 1: Define $U$ and $K=A(U)$.} Let
\[
U=\{x\in\ell_N^p:\|x\|_p\leq1\},
\qquad
K=A(U)\subset\mathbb C^m.
\]

Since the space is finite-dimensional, $U$ is
compact and convex. Moreover, $A$ is linear and
continuous. Hence $K=A(U)$ is also compact and
convex.

\medskip
\noindent
\textit{Step 2: Compute the support function $h_K(a)$.} We regard $\mathbb C^m$ as a real Euclidean space. The support
function of $K$ is defined by
\[
h_K(a)=\sup_{z\in K}\operatorname{Re}\ip{z}{a}
      =\sup_{\norm{x}_p\le 1}\operatorname{Re}\ip{Ax}{a}.
\]

By H\"older's inequality,
for every $x\in\ell_N^p$ with $\|x\|_p\leq1$,
we have
\[
\begin{aligned}
\operatorname{Re}\langle Ax,a\rangle
&=\operatorname{Re}\langle x,A^*a\rangle\\
&\leq|\langle x,A^*a\rangle|\\
&\leq\|x\|_p\|A^*a\|_q\\
&\leq\|A^*a\|_q.
\end{aligned}
\]
This yields
\[
h_K(a)
=
\sup_{\|x\|_p\leq 1}
\operatorname{Re}\langle Ax,a\rangle
\leq
\|A^*a\|_q.
\]

To prove that $h_K(a)=\|A^*a\|_q $ holds, we take the test vector defined as follows
\[
x_j=
\frac{|(A^*a)_j|^{q-1}
e^{i\arg((A^*a)_j)}}
{\|A^*a\|_q^{q-1}},
\qquad j=1,\ldots,N,
\]
where $A^*a\neq0$.
Since $(q-1)p=q$, we obtain
\[
\begin{aligned}
\|x\|_p^p
&=\sum_{j=1}^N
\frac{|(A^*a)_j|^{(q-1)p}}
{\|A^*a\|_q^{(q-1)p}}\\
&=\frac{\sum_{j=1}^N|(A^*a)_j|^q}
{\|A^*a\|_q^q}\\
&=1.
\end{aligned}
\]

Furthermore,
\[
\begin{aligned}
\operatorname{Re}\langle x,A^*a\rangle
&=\frac{1}{\|A^*a\|_q^{q-1}}
\sum_{j=1}^N
|(A^*a)_j|^q\\
&=\|A^*a\|_q.
\end{aligned}
\]

The case $A^*a=0$ is trivial. Combining the two cases, we conclude that
\[
h_K(a)=\|A^*a\|_q,
\qquad a\in\mathbb C^m.
\]
\textit{Step 3: Establish the ball-inclusion criterion.} We assert that, for every $r\geq0$,
\begin{equation}
rB_2^m\subset K
\quad\Longleftrightarrow\quad
r\|a\|_2\leq h_K(a),
\quad a\in\mathbb C^m,
\label{eq:ball-inclusion}
\end{equation}
where $B_2^m=\{y\in\mathbb C^m:\|y\|_2\leq1\}$.

To prove the above equivalence relation, we first assume that $rB_2^m\subset K$ holds.
Since $rB_2^m\subset K$, we have
\[
h_{rB_2^m}(a)
=
\sup_{z\in rB_2^m}\operatorname{Re}\langle z,a\rangle
\leq
\sup_{z\in K}\operatorname{Re}\langle z,a\rangle
=
h_K(a).
\]

On the other hand, the Cauchy--Schwarz inequality holds
\[
\operatorname{Re}\langle z,a\rangle
\leq \|z\|_2\|a\|_2
\leq r\|a\|_2,
\qquad \forall z\in rB_2^m.
\]

It is easy to verify that equality is attained
when $a\neq0$  and 
$
z=\frac{r}{\|a\|_2}a.
$

Therefore,
\[
h_{rB_2^m}(a)=r\|a\|_2\leq h_K(a),
\]

Conversely, we suppose that
\[
r\|a\|_2\leq h_K(a)
\qquad\text{for every }a\in\mathbb C^m,
\]
but assume that $rB_2^m\not\subset K$.
Then ,we choose $y_0\in rB_2^m\setminus K$. Since $K$ is closed and convex,
the finite-dimensional strict separation theorem
provides a nonzero vector $a\in\mathbb C^m$ such that
\[
\operatorname{Re}\langle y_0,a\rangle
>
\sup_{z\in K}\operatorname{Re}\langle z,a\rangle
=h_K(a).
\]

However, since $y_0\in rB_2^m$, we have
\[
\begin{aligned}
\operatorname{Re}\langle y_0,a\rangle
&\leq |\langle y_0,a\rangle|\\
&\leq \|y_0\|_2\|a\|_2\\
&\leq r\|a\|_2\\
&\leq h_K(a),
\end{aligned}
\]
which is a contradiction. This proves~\eqref{eq:ball-inclusion}.

\medskip
\noindent
\textit{Step 4: Show that $\delta(A)>0$ and obtain
$\delta(A)B_2^m\subset K$.} Since $A$ is surjective, its adjoint $A^*$ is
injective. Thus
\[
A^*a\neq0\qquad\text{whenever }a\neq0.
\]

The function $a\mapsto\|A^*a\|_q$ is continuous,
and the Euclidean unit sphere in $\mathbb C^m$
is compact. It follows that
\[
\delta(A)
=\min_{\|a\|_2=1}\|A^*a\|_q>0.
\]

Now let $a\in\mathbb C^m$ be arbitrary. If $a\neq0$,
then, by the homogeneity of the norm and the
definition of $\delta(A)$,
\[
\begin{aligned}
h_K(a)
&=\|A^*a\|_q\\
&=\|a\|_2
\left\|A^*\left(\frac{a}{\|a\|_2}\right)\right\|_q\\
&\geq\delta(A)\|a\|_2.
\end{aligned}
\]

The same inequality is trivial when $a=0$.
Consequently, by~\eqref{eq:ball-inclusion},
\[
\delta(A)B_2^m\subset K.
\]

\medskip
\noindent
\textit{Step 5: Construct an exact preimage using the
ball-inclusion criterion.} Let $y\in\mathbb C^m$ be arbitrary. If $y=0$, simply take $x=0$. Then
\[
Ax=0=y,\qquad
\|x\|_p=0\leq\frac{\|y\|_2}{\delta(A)}.
\]

Now suppose that $y\neq0$. Since
\[
\left\|
\frac{\delta(A)}{\|y\|_2}y
\right\|_2
=\delta(A),
\]
we have
\[
\frac{\delta(A)}{\|y\|_2}y
\in\delta(A)B_2^m
\subset K=A(U).
\]

By the definition of $K$, there exists $u\in U$
such that
\[
Au=\frac{\delta(A)}{\|y\|_2}y,
\qquad \|u\|_p\leq1.
\]

Define
\[
x=\frac{\|y\|_2}{\delta(A)}u.
\]
A direct computation gives\[
Ax=y,\qquad
\|x\|_p\leq\frac{\|y\|_2}{\delta(A)}.
\]

This completes the proof.
\end{proof}

\begin{remark}
We claim that $\delta(A)$ is the largest radius
$r\geq0$ such that $ rB_2^m\subset K.$
In fact, by~\eqref{eq:ball-inclusion},
we have
\[
\begin{aligned}
rB_2^m\subset K
&\Longleftrightarrow
r\|a\|_2\leq\|A^*a\|_q,
\qquad \forall a\in\mathbb C^m\\
&\Longleftrightarrow
r\leq\min_{\|a\|_2=1}\|A^*a\|_q\\
&=\delta(A).
\end{aligned}
\]

This also shows that the constant $1/\delta(A)$
in the preimage estimate of
Lemma~\ref{lem:finite-dimensional-preimage}
is optimal among all uniform constants.
\end{remark}

We can now apply Lemma~\ref{lem:finite-dimensional-preimage} to the matrices $C_{d,n}$.

\begin{theorem}\label{thm:exact-preimages}
For every $d\geq0$, $n\geq1$, and
$y\in\mathbb C^{d+1}$, there exists
$x\in\mathbb C^{n+d+1}$ such that
\[
C_{d,n}x=y,
\qquad
\|x\|_{\ell^p}
\leq\frac{\|y\|_2}{\gamma_d(n)},
\]
where the $\ell^\infty$ norm is understood when
$X=c_0(V_\infty,\rho)$.
\end{theorem}

\begin{proof}
By definition, we obtain
$
\delta(C_{d,n})
=
\min_{\|a\|_2=1}\|C_{d,n}^*a\|_{\ell^q}
=
\gamma_d(n).
$
Since $C_{d,n}$ has full row rank and 
$\gamma_d(n)>0$, we can apply
Lemma~\ref{lem:finite-dimensional-preimage}
to $A=C_{d,n}$. 
\end{proof}

\section{Dynamical criteria for general weights}

\begin{theorem}\label{thm:dynamical-criteria}
Let $B$ be the backward shift, and suppose that $B$ is bounded on
\[
X=\ell^p(V_\infty,\rho),\quad 1\leq p<\infty,
\qquad\text{or}\qquad
X=c_0(V_\infty,\rho).
\]
For every $d\ge0$ and $n\ge1$, define $\gamma_d(n)$ by~\eqref{eq:gamma-definition}. Then the following assertions hold:
\begin{enumerate}[label=\textup{(\alph*)},leftmargin=2.4em]
\item The following assertions are equivalent:
\begin{enumerate}[label=\textup{(\roman*)},leftmargin=2.4em]
\item $B$ is hypercyclic on X;
\item $B$ is weakly mixing on X;
\item There exists a strictly increasing sequence $(n_k)_{k\ge1}$ of positive integers such that, for every fixed $d\ge0$,
\begin{equation}
\lim_{k\to\infty}\gamma_d(n_k)=+\infty.
\label{eq:hypercyclicity-sequence}
\end{equation}
\end{enumerate}

\item The following assertions are equivalent:
\begin{enumerate}[label=\textup{(\roman*)},leftmargin=2.4em]
\item $B$ is mixing on X;
\item For every fixed $d\geq 0$,
\begin{equation}
\lim_{n\to\infty}\gamma_d(n)=+\infty.
\label{eq:mixing-sequence}
\end{equation}
\end{enumerate}
\end{enumerate}
\end{theorem}

\begin{proof}
\noindent\emph{\textup{(a)}} We only need to prove $(iii)\Rightarrow(ii)$ and $(i)\Rightarrow(iii)$.
We first present the proof for
$\ell^p(V,\rho)$, where $1<p<\infty$. The other two cases can be
handled similarly.

\smallskip
$(iii)\Rightarrow(ii).$
Assume that there exists a strictly increasing
sequence $(n_k)$ such that
\[
\lim_{k\to\infty}\gamma_d(n_k)=+\infty
\qquad\text{for every fixed }d\geq0.
\]
We prove that $B$ is weakly mixing by showing
that $B\oplus B$ is topologically transitive.

Let $U_1,U_2,V_1,V_2$ be nonempty open subsets
of $\ell^p(V_\infty,\rho)$. By the density of
$c_{00}$, we can choose
\[
f_i\in U_i\cap c_{00},
\qquad
g_i\in V_i\cap c_{00},
\qquad i=1,2.
\]

Since $g_1,g_2\in c_{00}$, there exists
$D\in\mathbb N_0$ such that
\[
g_i=\sum_{d=0}^D g_{i,d},
\qquad
\operatorname{supp}(g_{i,d})\subset D_d,
\qquad i=1,2.
\]
For each $i=1,2$ and $d=0,\ldots,D$, put
\[
y_i^{(d)}
=
\left(
|\rho_{v_{s,d-s}}|
g_{i,d}(v_{s,d-s})
\right)_{s=0}^d
\in\mathbb C^{d+1}.
\]

By Theorem \ref{thm:exact-preimages}, for each $i=1,2$,
$d=0,\ldots,D$, and $k\geq1$, there exists
a vector $x_{i,k}^{(d)}$ satisfying
\begin{equation}
C_{d,n_k}x_{i,k}^{(d)}=y_i^{(d)},
\qquad
\|x_{i,k}^{(d)}\|_{\ell^p}
\leq
\frac{\|y_i^{(d)}\|_2}{\gamma_d(n_k)}.
\label{eq:preimage-vector}
\end{equation}
It follows that
\[
\lim_{k\to\infty}
\|x_{i,k}^{(d)}\|_{\ell^p}=0.
\]

For each $i=1,2$, $d=0,\ldots,D$, and $k\geq1$,
define $h_{d,k}^{(i)}$, supported on $D_{n_k+d}$,
by
\[
h_{d,k}^{(i)}(v_{r,n_k+d-r})
=
\frac{(x_{i,k}^{(d)})_r}
{|\rho_{v_{r,n_k+d-r}}|},
\qquad
0\leq r\leq n_k+d.
\]

By Lemma~3.1, for each $0\leq s\leq d$,
the following identity holds:
\[
(C_{d,n_k}x_{i,k}^{(d)})_s
=
|\rho_{v_{s,d-s}}|
(B^{n_k}h_{d,k}^{(i)})(v_{s,d-s}).
\]

Combining this identity with
\eqref{eq:preimage-vector}, we obtain
\[
\begin{aligned}
(B^{n_k}h_{d,k}^{(i)})(v_{s,d-s})
&=
\frac{(C_{d,n_k}x_{i,k}^{(d)})_s}
{|\rho_{v_{s,d-s}}|}\\
&=
\frac{(y_i^{(d)})_s}
{|\rho_{v_{s,d-s}}|}\\
&=
g_{i,d}(v_{s,d-s}).
\end{aligned}
\]
Since both $B^{n_k}h_{d,k}^{(i)}$ and $g_{i,d}$
are supported on $D_d$, it follows that
\begin{equation}
B^{n_k}h_{d,k}^{(i)}=g_{i,d},
\qquad
0\leq d\leq D,\quad i=1,2,\quad k\geq1.
\label{eq:diagonal-preimage}
\end{equation}

The definition of the norm also gives
\[
\lim_{k\to\infty}
\|h_{d,k}^{(i)}\|_{\ell^p(V_\infty,\rho)}
=
\lim_{k\to\infty}
\|x_{i,k}^{(d)}\|_{\ell^p}
=0.
\]

Set
\[
h_k^{(i)}=\sum_{d=0}^D h_{d,k}^{(i)},
\qquad i=1,2.
\]
By \eqref{eq:diagonal-preimage}, we have
\[
\begin{aligned}
B^{n_k}h_k^{(i)} =\sum_{d=0}^D B^{n_k}h_{d,k}^{(i)} =\sum_{d=0}^D g_{i,d}=g_i.
\end{aligned}
\]

Since the sum is finite, we obtain
\[
\begin{aligned}
\lim_{k\to\infty}
\|h_k^{(i)}\|_{\ell^p(V_\infty,\rho)}
&\leq
\lim_{k\to\infty}
\sum_{d=0}^D
\|h_{d,k}^{(i)}\|_{\ell^p(V_\infty,\rho)}\\
&=
\sum_{d=0}^D
\lim_{k\to\infty}
\|h_{d,k}^{(i)}\|_{\ell^p(V_\infty,\rho)}\\
&=0,
\qquad i=1,2.
\end{aligned}
\]
Hence \[
\lim_{k\to\infty}\|h_k^{(i)}\|_{\ell^p(V_\infty,\rho)}=0.
\]

Since $f_i\in c_{00}$, we have
$B^{n_k}f_i=0$ for all sufficiently large $k$.
Consequently, since $U_i$ is open with $f_i\in U_i$,  we have
\[
f_i+h_k^{(i)}\in U_i,\qquad
B^{n_k}(f_i+h_k^{(i)})
=B^{n_k}f_i+B^{n_k}h_k^{(i)}
=g_i\in V_i,
\]
for sufficiently large $k$ and
$i=1,2$.

It follows that
\[
(B\oplus B)^{n_k}(U_1\times U_2)
\cap
(V_1\times V_2)
\neq\varnothing.
\]
Therefore, $B\oplus B$ is topologically transitive,
and hence $B$ is weakly mixing.
The standard implication $(ii)\Rightarrow(i)$
then shows that $B$ is hypercyclic.

\medskip
$(i)\Rightarrow(iii).$
Since $L_1L_2=L_2L_1$, both $L_1$ and $L_2$ commute with $B$. Moreover, pointwise,
\[
\begin{aligned}
|(L_mf)(v_{i,j})|
&\leq |f(v_{i+1,j})|+|f(v_{i,j+1})|\\
&=(B|f|)(v_{i,j}),
\qquad m=1,2.
\end{aligned}
\]

By the lattice monotonicity of the weighted $\ell^p$ norms,
\[
\norm{L_mf}_{\ell^p(V_\infty,\rho)}
\le\norm{B|f|}_{\ell^p(V_\infty,\rho)}
\le\norm B\,\norm f_{\ell^p(V_\infty,\rho)},
\qquad m=1,2.
\]
In particular, both $L_1$ and $L_2$ are bounded on ${\ell^p(V_\infty,\rho)}$. Since $K$ is fixed, there exists a constant $M_K>1$ such that
\[
\begin{aligned}
\|L_1^{K-s}L_2^{K-d+s}\|
&\leq
\|L_1\|^{K-s}\|L_2\|^{K-d+s}\\
&<M_K,
\end{aligned}
\]
for all $0\le s\le d\le K$.

For $0\le s\le d\le K$, by the definitions of the operators $L_1$ and $L_2$, we have
\begin{equation}
L_1^{K-s}L_2^{K-d+s}e_{v_{K,K}}
=e_{v_{s,d-s}}.
\label{eq:coordinate-shift-basis}
\end{equation}

Suppose that $B$ is hypercyclic. Given $\varepsilon>0$,
by the density of hypercyclic vectors, we can choose an arbitrarily large n and $z\in\ell^p(V_\infty,\rho)$ such that
\begin{equation}
\|z\|_{\ell^p(V_\infty,\rho)}<\varepsilon
\quad\text{and}\quad
\|B^nz-e_{v_{K,K}}\|_{\ell^p(V_\infty,\rho)}
<\varepsilon.
\label{eq:hypercyclic-approximation}
\end{equation}

For $0\le s\le d\le K$, since $P_{n+d}$ is
contractive, we have
\[
\begin{aligned}
&\left\|
P_{n+d}L_1^{K-s}L_2^{K-d+s}z
\right\|_{\ell^p(V_\infty,\rho)}
\\
&\quad\le
\|P_{n+d}\|
\left\|L_1^{K-s}L_2^{K-d+s}\right\|
\|z\|_{\ell^p(V_\infty,\rho)}
\\
&\quad<M_K\varepsilon.
\end{aligned}
\]

Furthermore, by \eqref{eq:diagonal-projection},
\eqref{eq:coordinate-shift-basis}, and the commutation
relations $L_1B=BL_1$ and $L_2B=BL_2$, we obtain
\[
\begin{aligned}
&\left\|
B^nP_{n+d}L_1^{K-s}L_2^{K-d+s}z
-e_{v_{s,d-s}}
\right\|_{\ell^p(V_\infty,\rho)}
\\
&=
\left\|
P_dB^nL_1^{K-s}L_2^{K-d+s}z
-e_{v_{s,d-s}}
\right\|_{\ell^p(V_\infty,\rho)}
\\
&=
\left\|
P_dL_1^{K-s}L_2^{K-d+s}B^nz
-P_dL_1^{K-s}L_2^{K-d+s}e_{v_{K,K}}
\right\|_{\ell^p(V_\infty,\rho)}
\\
&=
\left\|
P_dL_1^{K-s}L_2^{K-d+s}
\left(B^nz-e_{v_{K,K}}\right)
\right\|_{\ell^p(V_\infty,\rho)}
\\
&\leq
\|P_d\|\,
\|L_1^{K-s}L_2^{K-d+s}\|\,
\|B^nz-e_{v_{K,K}}\|_{\ell^p(V_\infty,\rho)}
\\
&<M_K\varepsilon.
\end{aligned}
\]

It follows that
\begin{equation}
\begin{aligned}
&\left\|
P_{n+d}L_1^{K-s}L_2^{K-d+s}z
\right\|_{\ell^p(V_\infty,\rho)}
<M_K\varepsilon,
\\
&\left\|
B^nP_{n+d}L_1^{K-s}L_2^{K-d+s}z
-e_{v_{s,d-s}}
\right\|_{\ell^p(V_\infty,\rho)}
<M_K\varepsilon.
\end{aligned}
\label{eq:diagonal-error}
\end{equation}

For $0\le r\le n+d$, define
\[
\begin{aligned}
(x_{d,s})_r
={}&\abs{\rho_{v_{r,n+d-r}}}
\left(
P_{n+d}L_1^{K-s}L_2^{K-d+s}z
\right)(v_{r,n+d-r}).
\end{aligned}
\]
Since $P_{n+d}L_1^{K-s}L_2^{K-d+s}z$
is supported on $D_{n+d}$, it follows that
\begin{equation}
\begin{aligned}
\|x_{d,s}\|_{\ell^p}
&=
\left(
\sum_{r=0}^{n+d}
|\rho_{v_{r,n+d-r}}|^p
\left|
\left(
P_{n+d}L_1^{K-s}L_2^{K-d+s}z
\right)(v_{r,n+d-r})
\right|^p
\right)^{1/p}
\\
&=
\left(
\sum_{i,j\geq0}
|\rho_{v_{i,j}}|^p
\left|
\left(
P_{n+d}L_1^{K-s}L_2^{K-d+s}z
\right)(v_{i,j})
\right|^p
\right)^{1/p}
\\
&=
\left\|
P_{n+d}L_1^{K-s}L_2^{K-d+s}z
\right\|_{\ell^p(V_\infty,\rho)}
\\
&<M_K\varepsilon.
\end{aligned}
\label{the3}
\end{equation}

By Lemma~\ref{lem:diagonal-iterate}, for
$0\le t\le d$,
\[
\begin{aligned}
(C_{d,n}x_{d,s})_t
={}&\abs{\rho_{v_{t,d-t}}}
\left(
B^nP_{n+d}L_1^{K-s}L_2^{K-d+s}z
\right)(v_{t,d-t}).
\end{aligned}
\]

Here $e_s$ denotes the $s$-th standard basis vector
of $\mathbb C^{d+1}$, that is,
$(e_s)_t=\delta_{st}$ for $0\leq t\leq d$.
Note that
\[
\begin{aligned}
\abs{\rho_{v_{s,d-s}}}e_s
=
\left(
\abs{\rho_{v_{t,d-t}}}
e_{v_{s,d-s}}(v_{t,d-t})
\right)_{t=0}^{d}.
\end{aligned}
\]

By the definition of $B$, we deduce that $B^n{P_{n+d}L_1^{K-s}L_2^{K-d+s}z}_{d,s}
-e_{v_{s,d-s}}$ is supported on $D_d$. Therefore,
\[
\begin{aligned}
&\norm{C_{d,n}x_{d,s}
-\abs{\rho_{v_{s,d-s}}}e_s}_{\ell^p}\\
&=
\left(\sum_{t=0}^{d}
\abs{\rho_{v_{t,d-t}}}^p
\left|
\left(B^n{P_{n+d}L_1^{K-s}L_2^{K-d+s}z}
-e_{v_{s,d-s}}\right)(v_{t,d-t})
\right|^p\right)^{1/p}\\
&=
\left(\sum_{i,j\geq0}
\abs{\rho_{v_{i,j}}}^p
\left|
\left(B^n{P_{n+d}L_1^{K-s}L_2^{K-d+s}z}
-e_{v_{s,d-s}}\right)(v_{i,j})
\right|^p\right)^{1/p}\\
&=
\norm{B^n{P_{n+d}L_1^{K-s}L_2^{K-d+s}z}
-e_{v_{s,d-s}}}_{\ell^p(V_\infty,\rho)}\\
&< M_K\varepsilon,
\end{aligned}
\]
where the last inequality follows from \eqref{eq:diagonal-error}. We therefore obtain the following estimate in the Euclidean norm:
\begin{equation}
\begin{aligned}
&\norm{C_{d,n}x_{d,s}
-\abs{\rho_{v_{s,d-s}}}e_s}_2\\
&=\left(\sum_{t=0}^{d}
\left|
(C_{d,n}x_{d,s}
-\abs{\rho_{v_{s,d-s}}}e_s)_t
\right|^2\right)^{1/2}\\
&\leq
\left(\sum_{t=0}^{d}
\norm{C_{d,n}x_{d,s}
-\abs{\rho_{v_{s,d-s}}}e_s}_{\ell^p}^2
\right)^{1/2}\\
&=\sqrt{d+1}\,
\norm{C_{d,n}x_{d,s}
-\abs{\rho_{v_{s,d-s}}}e_s}_{\ell^p}\\
&<\sqrt{d+1}M_K\varepsilon.
\end{aligned}
\label{eq:uniform-coordinate-estimate}
\end{equation}

We now estimate $\gamma_d(n)$. Fix $d\le K$ and put
\[
m_d=\min_{0\le s\le d}
\abs{\rho_{v_{s,d-s}}}>0.
\]
Let $a=(a_0,\ldots,a_d)\in\mathbb C^{d+1}$ satisfy $\norm a_2=1$. Since
$
\sum_{s=0}^{d}|a_s|^2=1,
$
there is an index $s\in\{0,\ldots,d\}$ such that
\[
|a_s|\ge\frac{1}{\sqrt{d+1}}.
\]

For this index, \eqref{the3}, \eqref{eq:uniform-coordinate-estimate}, and Hölder's inequality give
\begin{align*}
\frac{m_d}{\sqrt{d+1}}
&\le \abs{\rho_{v_{s,d-s}}}|a_s|\\
&=\bigl|\ip{a}{\abs{\rho_{v_{s,d-s}}}e_s}\bigr|\\
&\le
\bigl|\ip{a}{C_{d,n}x_{d,s}}\bigr|
+
\bigl|\ip{a}{\abs{\rho_{v_{s,d-s}}}e_s-C_{d,n}x_{d,s}}\bigr|\\
&\le
\norm{C_{d,n}^*a}_{\ell^q}\norm{x_{d,s}}_{\ell^p}
+
\norm a_2
\norm{C_{d,n}x_{d,s}
-\abs{\rho_{v_{s,d-s}}}e_s}_2\\
&<
M_K\varepsilon
\bigl(\norm{C_{d,n}^*a}_{\ell^q}
+\sqrt{d+1}\bigr).
\end{align*}

Rearranging and taking the minimum over all $a$ with $\norm a_2=1$, we obtain
\begin{equation}
\gamma_d(n)
>
\frac{m_d}{\sqrt{d+1}M_K\varepsilon}
-\sqrt{d+1},
\qquad 0\le d\le K.
\label{eq:gamma-lower-bound}
\end{equation}
The same integer $n$ works for all $0\le d\le K$.

For each $K\ge1$, choose $\varepsilon_K>0$ sufficiently small that
\[
\frac{m_d}{\sqrt{d+1}M_K\varepsilon_K}
-\sqrt{d+1}
\ge K,
\qquad 0\le d\le K.
\]
This is possible since there are only finitely many such indices $d$. By \eqref{eq:hypercyclic-approximation}, the approximation can be achieved at arbitrarily large times. We can therefore choose recursively a strictly increasing sequence $(n_K)$ and hypercyclic vectors $z_K\in {\ell^p(V_\infty,\rho)}$ such that
\[
\norm{z_K}_{\ell^p(V_\infty,\rho)}<\varepsilon_K,
\qquad
\norm{B^{n_K}z_K-e_{v_{K,K}}}_{\ell^p(V_\infty,\rho)}
<\varepsilon_K.
\]

Applying \eqref{eq:gamma-lower-bound} at each stage, we obtain
\[
\gamma_d(n_K)> K,
\qquad 0\le d\le K.
\]
Thus, for every fixed \(d \ge 0\), we have
\[
\lim_{K\to\infty} \gamma_d(n_K) = +\infty.
\]
This proves \textup{(iii)} and completes the proof of \textup{(a)}.

\medskip
\noindent\emph{\textup{(b)}}
The proof of  $(ii)\Rightarrow(i)$ follows the same argument as in part~\textup{(a)}, with the full sequence $(n)_{n\geq1}$ in place of the subsequence $(n_k)_{k\geq1}$.
Conversely, suppose that $B$ is mixing. Fix $d\geq 0$ and choose
an integer $K\geq\max\{1,d\}$. For each $\varepsilon>0$, we can choose
$N\in\mathbb{N}$ such that for every $n>N$ there is a vector
$z_n\in\ell^p(V_\infty,\rho)$ satisfying
\begin{equation}
\|z_n\|_{\ell^p(V_\infty,\rho)}<\varepsilon
\quad\text{and}\quad
\|B^nz_n-e_{v_{K,K}}\|_{\ell^p(V_\infty,\rho)}<\varepsilon.
\end{equation}

Hence, by similar steps we can deduce
\[
\gamma_d(n)>
\frac{m_d}{\sqrt{d+1}\,M_K\varepsilon}-\sqrt{d+1}
\qquad\text{for every } n>N.
\] 

Since $\varepsilon>0$ is arbitrary and $M_K$ is independent of
$\varepsilon$ and $n$, it follows that
\[
\lim_{n\to\infty}\gamma_d(n)=+\infty.
\]

This proves (ii) for the full sequence.
\end{proof}

\begin{corollary}
\label{cor:hilbert-space}
Let $B$ be the backward shift, and suppose that $B$ is bounded on $\ell^2(V_\infty,\rho)$.
For every $d\geq0$ and $n\geq1$, we have
\[
\gamma_d(n)
=
\sigma_{\min}(C_{d,n})
\]
where $\sigma_{\min}(C_{d,n})$ denotes the
smallest singular value of $C_{d,n}$.
Consequently, the following assertions hold:
\begin{enumerate}[label=\textup{(\alph*)},leftmargin=2.4em]
\item The following assertions are equivalent:
\begin{enumerate}[label=\textup{(\roman*)},leftmargin=2.4em]
\item $B$ is hypercyclic on $\ell^2(V_\infty,\rho)$;
\item $B$ is weakly mixing on $\ell^2(V_\infty,\rho)$;
\item There exists a strictly increasing sequence
$(n_k)_{k\geq1}$ of positive integers such that,
for every fixed $d\geq0$,
\[
\lim_{k\to\infty}
\sigma_{\min}(C_{d,n_k})=+\infty.
\]
\end{enumerate}

\item The following assertions are equivalent:
\begin{enumerate}[label=\textup{(\roman*)},leftmargin=2.4em]
\item $B$ is mixing on $\ell^2(V_\infty,\rho)$;
\item For every fixed $d\geq 0$,
\begin{equation}
\lim_{n\to\infty}\sigma_{\min}(C_{d,n})=+\infty.
\label{col-0}
\end{equation}
\end{enumerate}
\end{enumerate}
\end{corollary}

\begin{proof}
Since $p=2$, the conjugate exponent is $q=2$.
By the definition of $\gamma_d(n)$ in~\eqref{eq:gamma-definition},
we have
$
\gamma_d(n)
=
\min_{\|a\|_2=1}
\|C_{d,n}^{*}a\|_2.
$
By the Rayleigh–Ritz characterization of the smallest eigenvalue of a Hermitian matrix(see \cite[Theorem 4.2.2]{HornJohnson}), we obtain
\[
\begin{aligned}
\gamma_d(n)^2
&=
\min_{\|a\|_2=1}
\|C_{d,n}^{*}a\|_2^2\\
&=
\min_{\|a\|_2=1}
\langle C_{d,n}C_{d,n}^{*}a,a\rangle\\
&=
\lambda_{\min}(C_{d,n}C_{d,n}^{*}).
\end{aligned}
\]

Since $C_{d,n}$ has full row rank, the matrix
$C_{d,n}C_{d,n}^{*}$ is positive definite. In particular, $ \sigma_{\min}(C_{d,n})
=
\sqrt{\lambda_{\min}(C_{d,n}C_{d,n}^{*})}. $
Combining the above identities, we obtain
\[
\gamma_d(n)
=
\sqrt{\lambda_{\min}(C_{d,n}C_{d,n}^{*})}
=
\sigma_{\min}(C_{d,n}).
\]

Substituting this identity into Theorem~\ref{thm:dynamical-criteria} completes the proof of the corollary.
\end{proof}

Next, we use Theorem 4.1 to rederive \cite[Theorem~2.3]{Baranov2026}. This provides a proof method different from that in \cite{Baranov2026}. Specifically, by applying Theorem~\ref{thm:dynamical-criteria} to the special case of radial weights, we obtain the following corollary.

\begin{corollary}
\label{cor:exponential-growth}
Let $B$ be the backward shift considered above, and suppose that $B$ is bounded on $X$. Then the following assertions hold:
\begin{itemize}
  \item[(i)] If
  \[
    \limsup_{i+j\to\infty}
    \abs{\rho_{v_{i,j}}}^{\,1/(i+j)}<2,
  \]
  then $B$ is mixing on $X$.

  \item[(ii)] If there exists a constant $c>0$
  such that
  \[
    \abs{\rho_{v_{i,j}}}\geq c\,2^{i+j},
    \qquad i,j\geq0,
  \]
  then $B$ is not hypercyclic on $X$.
\end{itemize}
\end{corollary}

\begin{proof}
In order to prove \textup{(i)}, we first establish a coefficient
estimate.
Fix $d\geq0$, let $q\in[1,\infty]$, and let
\[
P(z)=\sum_{s=0}^{d}b_sz^s,
\qquad b=(b_0,\ldots,b_d)^T\in\mathbb C^{d+1}.
\]

We denote by $\operatorname{coeff}((1+z)^nP(z))$
the vector of coefficients of $(1+z)^nP(z)$
with respect to the ordered basis
$(1,z,\ldots,z^{n+d})$.
And $c_d$ denotes a positive
constant depending only on $d$, whose value may
change from one occurrence to another.

For $j=0,1,\ldots,d$, choose
$
z_j=e^{ij/\sqrt n}.
$
Consider the Vandermonde matrix
\[
V_n=(z_j^s)_{j,s=0}^{d}
=
\begin{pmatrix}
1 & z_0 & z_0^2 & \cdots & z_0^d\\
1 & z_1 & z_1^2 & \cdots & z_1^d\\
1 & z_2 & z_2^2 & \cdots & z_2^d\\
\vdots & \vdots & \vdots & \ddots & \vdots\\
1 & z_d & z_d^2 & \cdots & z_d^d
\end{pmatrix}.
\]

Since $d$ is fixed, for $0\leq j<k\leq d$ and
all sufficiently large $n$, we have
$
0<\frac{k-j}{2\sqrt n}\leq\frac{\pi}{2}.
$
Then, by the inequality
$\sin t\geq 2t/\pi$ for $0\leq t\leq\pi/2,$
we obtain
\[
\begin{aligned}
|z_k-z_j|
&=\left|e^{ik/\sqrt n}-e^{ij/\sqrt n}\right|\\
&=\left|
\cos\frac{k}{\sqrt n}
+i\sin\frac{k}{\sqrt n}
-\cos\frac{j}{\sqrt n}
-i\sin\frac{j}{\sqrt n}
\right|\\
&=2\left|\sin\frac{k-j}{2\sqrt n}\right|\\
&\geq \frac{2(k-j)}{\pi\sqrt n}\\
&\geq \frac{2}{\pi\sqrt n}.
\end{aligned}
\]

Consequently, the Vandermonde determinant satisfies
\begin{equation}
\begin{aligned}
|\det V_n|
&=\prod_{0\leq j<k\leq d}|z_k-z_j|\\
&\geq c_d n^{-\frac{d(d+1)}4}.
\end{aligned}
\label{eq:poly-det}
\end{equation}

Next, we estimate the inverse of $V_n$. For $0\leq j,s\leq d$, let $V_n^{(j,s)}$ denote the matrix obtained by deleting the $j$-th row and the $s$-th column from $V_n$. By the definition of the adjugate matrix, we obtain
\[
\bigl(\operatorname{adj}(V_n)\bigr)_{sj}
= (-1)^{j+s}\det V_n^{(j,s)}.
\]

Since $|z_j|=1$, expanding the determinant gives
\[
|\det V_n^{(j,s)}|\leq d! ,
\qquad 0\leq j,s\leq d.
\]

Using the standard inequality for any finite-dimensional matrix $A$, $\|A\|\leq\|A\|_{\mathrm F}$, where $\|\cdot\|_{\mathrm F}$ denotes the Frobenius norm, we obtain
\[
\begin{aligned}
\|\operatorname{adj}(V_n)\|
&\leq \|\operatorname{adj}(V_n)\|_{\mathrm F}\\
&=\left(
\sum_{s=0}^{d}\sum_{j=0}^{d}
|(\operatorname{adj}(V_n))_{sj}|^2
\right)^{1/2}\\
&\leq (d+1)d! .
\end{aligned}
\]

Then, we obtain
\begin{equation}
\|V_n^{-1}\|
=\frac{\|\operatorname{adj}(V_n)\|}{|\det V_n|}
\leq
\frac{(d+1)d!}{c_d}
n^{d(d+1)/4}.
\label{eq:poly-inverse}
\end{equation}

On the other hand, by the definition of $V_n$,
\[
V_nb=
\big(P(z_0),P(z_1),\ldots,P(z_d)\big)^T.
\]
Therefore,
\[
\begin{aligned}
\|b\|_2
&=\|V_n^{-1}V_nb\|_2\\
&\leq\|V_n^{-1}\|\|V_nb\|_2\\
&=\|V_n^{-1}\|
\left(\sum_{j=0}^{d}|P(z_j)|^2\right)^{1/2}\\
&\leq\sqrt{d+1}\,
\|V_n^{-1}\|
\max_{0\leq j\leq d}|P(z_j)|.
\end{aligned}
\]
Combining this with \eqref{eq:poly-inverse}, we conclude that
\begin{equation}
\max_{0\leq j\leq d}|P(z_j)|
\geq c_d n^{-\frac{d(d+1)}4}\|b\|_2.
\label{eq:poly-evaluation}
\end{equation}

We now estimate the factor $(1+z_j)^n$.
Since $j$ is fixed, the Taylor expansion of the cosine function gives
\[
\cos\frac{j}{2\sqrt n}
=1-\frac{j^2}{8n}+o\left(\frac1n\right).
\]
Thus, applying the classical limit
$
\lim_{n\to\infty}
\left(1+\frac{x}{n}\right)^n=e^x,
$
we obtain
\[
\lim_{n\to\infty}
\cos^n\frac{j}{2\sqrt n}
=e^{-j^2/8}>0.
\]

By the preservation of sign under limits, we obtain 
\begin{equation}
|1+z_j|^n\geq c_d2^n,
\qquad 0\leq j\leq d,
\label{eq:poly-factor}
\end{equation}
for all sufficiently large $n$.

It follows from \eqref{eq:poly-evaluation} and \eqref{eq:poly-factor} that
\begin{equation}
\begin{aligned}
\max_{0\leq j\leq d}
|(1+z_j)^nP(z_j)|
&\geq
c_d2^n\max_{0\leq j\leq d}|P(z_j)|\\
&\geq
c_d2^nn^{-\frac{d(d+1)}4}\|b\|_2.
\end{aligned}
\label{eq:poly-product}
\end{equation}

Finally, since $|z_j|=1$, for every $j=0,\ldots,d$,
we have
\begin{equation}
\begin{aligned}
|(1+z_j)^nP(z_j)|
&=\left|\sum_{r=0}^{n+d}
\left[\operatorname{coeff}
\big((1+z)^nP(z)\big)\right]_r z_j^r\right|\\
&\leq\sum_{r=0}^{n+d}
\left|\left[\operatorname{coeff}
\big((1+z)^nP(z)\big)\right]_r\right|\\
&=\left\|\operatorname{coeff}
\big((1+z)^nP(z)\big)\right\|_{\ell^1}\\
&\leq(n+d+1)
\left\|\operatorname{coeff}
\big((1+z)^nP(z)\big)\right\|_{\ell^q}.
\end{aligned}
\label{col1}
\end{equation}
Here, the last inequality follows from
\[
\|u\|_{\ell^1}
\leq(n+d+1)\|u\|_{\ell^q},
\qquad u\in\mathbb C^{n+d+1},
\]
for every $q\in[1,\infty]$. 

Since $d$ is fixed and $n\geq1$, we have
$
n+d+1\leq(d+2)n.
$
By combining \eqref{eq:poly-product} and \eqref{col1}, we see that
\begin{equation}
\left\|\operatorname{coeff}
\big((1+z)^nP(z)\big)\right\|_{\ell^q}
\geq c_d2^nn^{-{(1+\frac{d(d+1)}4})}\|b\|_2.
\label{eq:poly-coeff}
\end{equation}
This estimate holds for all sufficiently large $n$,
uniformly in $q\in[1,\infty]$ and $b\in\mathbb C^{d+1}$.

We now prove \textup{(i)}. 
Choose $\theta$ such that $\limsup_{i+j\to\infty}\abs{\rho_{v_{i,j}}}^{\,1/(i+j)}<\theta<2$. There exists $N_0$ such that
\[
\abs{\rho_{v_{i,j}}}\leq\theta^{\,i+j}
\qquad\text{whenever }i+j\geq N_0.
\]

Fix $d\geq0$. For any
$a=(a_0,\ldots,a_d)\in\mathbb C^{d+1}$ with
$\|a\|_2=1$, consider the polynomial
$
P_a(z)=\sum_{s=0}^{d}\abs{\rho_{v_{s,d-s}}}a_sz^s,
$
we have
\[
\begin{aligned}
\left(\sum_{s=0}^{d}
\abs{\rho_{v_{s,d-s}}}^2|a_s|^2\right)^{1/2}
&\geq
\left(\min_{0\leq s\leq d}
\abs{\rho_{v_{s,d-s}}}\right)
\left(\sum_{s=0}^{d}|a_s|^2\right)^{1/2}\\
&=\min_{0\leq s\leq d}\abs{\rho_{v_{s,d-s}}}>0.
\end{aligned}
\]

By the definition of $C_{d,n}$, for
$0\leq r\leq n+d$,
\[
(C_{d,n}^{*}a)_r
=
\frac{1}{\abs{\rho_{v_{r,n+d-r}}}}
\sum_{s=0}^{d}
\binom{n}{r-s}\abs{\rho_{v_{s,d-s}}}a_s.
\]

By the binomial theorem,
\[
\begin{aligned}
(1+z)^nP_a(z)
&=
\left(\sum_{k=0}^{n}\binom nk z^k\right)
\left(\sum_{s=0}^{d}\abs{\rho_{v_{s,d-s}}}a_sz^s\right)\\
&=
\sum_{s=0}^{d}\sum_{k=0}^{n}
\abs{\rho_{v_{s,d-s}}}a_s\binom nk z^{k+s}.
\end{aligned}
\]

Collecting terms with \(k+s=r\), the coefficient of \(z^r\) is
\[
\sum_{s=0}^{d}
\binom{n}{r-s}\left|\rho_{v_{s,d-s}}\right|a_s,
\]
where \(\binom{n}{t}=0\) if \(t\notin\{0,\ldots,n\}\).

Since
$
|\rho_{v_{r,n+d-r}}|\leq\theta^{n+d}
$
for all sufficiently large $n$, we may apply
\eqref{eq:poly-coeff} to $P_a$ to obtain
\[
\begin{aligned}
\|C_{d,n}^{*}a\|_{\ell^q}
&\geq
\theta^{-(n+d)}
\left\|\operatorname{coeff}
\big((1+z)^nP_a(z)\big)\right\|_{\ell^q}\\
&\geq
c_d\theta^{-(n+d)}2^n
n^{-\left(1+\frac{d(d+1)}4\right)}
\left(\sum_{s=0}^{d}
|\rho_{v_{s,d-s}}|^2|a_s|^2\right)^{1/2}\\
&\geq
c_d\left(\min_{0\leq s\leq d}
|\rho_{v_{s,d-s}}|\right)
\theta^{-d}\left(\frac{2}{\theta}\right)^n
n^{-\left(1+\frac{d(d+1)}4\right)}.
\end{aligned}
\]

The lower bound is independent of the choice of $a$.
Taking the minimum over all $a$ with $\|a\|_2=1$, we obtain
\[
\gamma_d(n)\geq
c_d\left(\min_{0\leq s\leq d}
\abs{\rho_{v_{s,d-s}}}\right)
\theta^{-d}
\left(\frac{2}{\theta}\right)^n
n^{-\left(1+\frac{d(d+1)}4\right)}.
\]
Since $\theta<2$ and $d$ is fixed, we obtain
\[
\lim_{n\to\infty}\gamma_d(n)=+\infty.
\]
Since $d$ was arbitrary, condition~\eqref{eq:mixing-sequence} of
Theorem~\ref{thm:dynamical-criteria} is satisfied. Therefore $B$ is mixing.

For (ii), suppose that
$
\abs{\rho_{v_{i,j}}}\geq c\,2^{i+j}, \text{for all }i,j\geq0.
$
For $d=0$, the matrix $C_{0,n}$ has only one row, and hence
\[
\begin{aligned}
\gamma_0(n)
&=
\left\|
\left(
\frac{|\rho_{v_{0,0}}|}{|\rho_{v_{r,n-r}}|}
\binom nr
\right)_{r=0}^{n}
\right\|_{\ell^q}\\
&\leq
\frac{|\rho_{v_{0,0}}|}{c\,2^n}
\left\|\left(\binom nr\right)_{r=0}^{n}\right\|_{\ell^q}\\
&\leq
\frac{|\rho_{v_{0,0}}|}{c\,2^n}
\sum_{r=0}^{n}\binom nr\\
&=\frac{|\rho_{v_{0,0}}|}{c}.
\end{aligned}
\]
Thus $\gamma_0(n)$ is bounded independently of $n$.

Thus, condition~\textup{(iii)} of Theorem~\ref{thm:dynamical-criteria}\textup{(a)}
fails for \(d=0\), and hence \(B\) is not hypercyclic.
\end{proof}

\begin{example} 
\normalfont
Let \(X=\ell^p(V_\infty,\rho)\) or \(c_0(V_\infty,\rho)\). We choose positive weights given by
\[
\rho_{v_{i,j}}=R^{i+j},\qquad i,j\geq0,
\]
where \(R\geq2\). Since
\[
\frac{\rho_{v_{i,j}}}{\rho_{v_{i+1,j}}}
=
\frac{\rho_{v_{i,j}}}{\rho_{v_{i,j+1}}}
=\frac1R,
\]
the backward shift \(B=L_1+L_2\) is bounded on \(X\) by~\eqref{in1}.

For \(d=0\), by the definition of \(\gamma_0(n)\), we have
\[
\begin{aligned}
\gamma_0(n)
&=\frac1{R^n}
\left\|\left(\binom n0,\binom n1,\ldots,\binom nn\right)\right\|_{\ell^q}\\
&\leq\frac1{R^n}\sum_{r=0}^n\binom nr\\
&=\left(\frac2R\right)^n.
\end{aligned}
\]
We consider two cases.

(a) If \(R=2\), then
\[
\limsup_{i+j\to\infty}
|\rho_{v_{i,j}}|^{1/(i+j)}=2,
\]
and \(\gamma_0(n)\leq1\) for all \(n\geq1\). Hence, by Theorem 4.1(a), \(B\) is not hypercyclic and therefore is not mixing.

(b) If \(R>2\), then
\[
\limsup_{i+j\to\infty}
|\rho_{v_{i,j}}|^{1/(i+j)}=R>2,
\]
and
\[
\lim_{n\to\infty}\gamma_0(n)=0.
\]
Thus, \(B\) is again not hypercyclic and hence is not mixing.

This example shows that the strict inequality in Corollary 4.3(i) cannot be replaced by a non-strict one.
\end{example}

\begin{example}
\label{ex:weak-mixing-not-mixing}
\normalfont
Let $X=c_0(V_\infty,\rho)$. Set $N_1=0$ and
\[
N_{k+1}=N_k+k^2+k+1,\qquad k\geq1.
\]
For each $k\geq1$, define
\[
\lambda_{N_k+t}=2^t,\qquad 0\leq t\leq k^2,
\]
and
\[
\lambda_{N_k+k^2+s}=2^{k^2},
\qquad 1\leq s\leq k.
\]

Put
\[
\abs{\rho_{v_{i,j}}}=\frac{2^{i+j}}{\lambda_{i+j}}.
\]

Since $\lambda_{m+1}\leq2\lambda_m$, we have
\[
\frac{|\rho_{v_{i,j}}|}{|\rho_{v_{i+1,j}}|}
=
\frac{\lambda_{i+j+1}}{2\lambda_{i+j}}\leq1,
\qquad
\frac{|\rho_{v_{i,j}}|}{|\rho_{v_{i,j+1}}|}
=
\frac{\lambda_{i+j+1}}{2\lambda_{i+j}}\leq1.
\]
Thus, condition~\eqref{in1} holds with \(C=1\). Hence \(B\) is bounded on \(X\).

For the corresponding matrices $C_{d,n}$, we have
\[
(C_{d,n}^*a)_r
=
\frac{\lambda_{n+d}}{2^n\lambda_d}
\sum_{s=0}^d\binom{n}{r-s}a_s.
\]

Let
$
P_a(z)=\sum_{s=0}^d a_sz^s.
$
As observed in the proof of Corollary~\ref{cor:exponential-growth}, the sum
$
\sum_{s=0}^d\binom{n}{r-s}a_s
$
is precisely the coefficient of $z^r$ in
$(1+z)^nP_a(z)$. Consequently,
\[
\|C_{d,n}^*a\|_1
=
\frac{\lambda_{n+d}}{2^n\lambda_d}
\left\|\operatorname{coeff}
\big((1+z)^nP_a(z)\big)\right\|_1.
\]

Applying \eqref{eq:poly-coeff} with $q=1$, we obtain,
for every fixed $d$ and all sufficiently large $n$,
\[
\left\|\operatorname{coeff}
\big((1+z)^nP_a(z)\big)\right\|_1
\geq c_d2^n n^{-(1+\frac{d(d+1)}4)}\|a\|_2.
\]
It follows that
\[
\|C_{d,n}^*a\|_1
\geq
\frac{c_d}{\lambda_d}
\lambda_{n+d}n^{-(1+\frac{d(d+1)}4)}\|a\|_2.
\]
Taking the minimum over $\|a\|_2=1$, we obtain
\[
\gamma_d(n)\geq
\frac{c_d}{\lambda_d}\lambda_{n+d}n^{-(1+\frac{d(d+1)}4)}.
\]

Let $n_k=N_k+k^2$. Since
$
 n_{k+1}-n_k=(k+1)(k+2)>0,
$
the sequence $(n_k)$ is strictly increasing. Moreover,
$n_k=O(k^3)$ and, for every fixed $d$ and all $k\geq d$,
$
\lambda_{n_k+d}=2^{k^2}.
$
Consequently, there exists a constant $c'_d$ such that
\[
\gamma_d(n_k) \ge c'_d2^{k^2}n_k^{-(1+\frac{d(d+1)}4)},
\]
it follows that \(\lim_{k\to\infty} \gamma_d(n_k) = +\infty\) for every fixed \(d\geq0\). By Theorem~\ref{thm:dynamical-criteria}\textup{(a)},
$B$ is hypercyclic and weakly mixing.

On the other hand, taking $d=0$ and using $q=1$,
we obtain
\[
\begin{aligned}
\gamma_0(n)
&=\left\|
\left(
\frac{\abs{\rho_{v_{0,0}}}}{\abs{\rho_{v_{r,n-r}}}}
\binom nr
\right)_{r=0}^n
\right\|_1\\
&=\frac{\lambda_n}{2^n}
\sum_{r=0}^n\binom nr
=\lambda_n.
\end{aligned}
\]

Since $\lambda_{N_{k+1}}=1$, we have
\[
\gamma_0(N_{k+1})=1,
\]
for every $k$. Thus condition~\eqref{eq:mixing-sequence} of Theorem~\ref{thm:dynamical-criteria}
fails, and $B$ is not mixing.

Therefore, this example gives a bounded weighted
backward shift which is hypercyclic and weakly
mixing, but not mixing.
\end{example}

\end{document}